\documentclass[11pt,a4paper]{article}
\usepackage[T1]{fontenc}
\usepackage{lmodern}
\usepackage[margin=24mm]{geometry}
\usepackage{amsmath,amssymb,amsthm,mathtools}
\usepackage{graphicx,booktabs}
\usepackage[hidelinks,pdfauthor={Marek Bozejko and Wojciech Bozejko},pdftitle={Isometric Hypercube Embeddings of Coxeter Groups via Positive Roots}]{hyperref}
\usepackage{microtype}
\newtheorem{theorem}{Theorem}
\newtheorem{corollary}[theorem]{Corollary}
\theoremstyle{definition}
\newtheorem{example}[theorem]{Example}
\newcommand{\R}{\mathbb R}
\newcommand{\N}{\mathcal N}
\newcommand{\dist}{d_S}
\newcommand{\cube}{\{0,1\}^{(R^+)}}
\DeclareMathOperator{\Cay}{Cay}
\title{Isometric Hypercube Embeddings of Coxeter Groups\\ via Positive Roots}
\author{%
Marek Bo\.{z}ejko$^{1}$ \qquad Wojciech Bo\.{z}ejko$^{2}$\\[0.6em]
{\small $^{1}$Institute of Mathematics, University of Wroclaw}\\
{\small\href{mailto:bozejko@gmail.com}{\texttt{bozejko@gmail.com}}}\\[0.5em]
{\small $^{2}$Department of Control and Quantum Computing,}\\
{\small Wroclaw University of Science and Technology}\\
{\small\href{mailto:wojciech.bozejko@pwr.edu.pl}{\texttt{wojciech.bozejko@pwr.edu.pl}}}}
\date{}
\begin{document}
\maketitle
\vspace{-0.8em}
\begin{abstract}
Let $(W,S)$ be a Coxeter system with word-length function $\ell$ and positive root system $R^+$. We give a direct construction of an isometric embedding of its Cayley graph into a Hamming cube indexed by $R^+$, using characteristic functions of inversion sets. The word distance between two elements equals the Hamming distance between their binary images and, equivalently, their squared Euclidean distance. When $W$ is finite, the dimension of the cube equals the length of the longest element of $W$ and is optimal even among arbitrary Euclidean representations of the word metric by squared distances. For infinite Coxeter groups, the dimension is the (possibly infinite) cardinality of $R^+$ and all image vectors have finite support. The positive-root coordinates give the classical metric identity without multiplicative normalization. We also record the resulting conditionally negative type property and an elementary proof of positive definiteness of the kernels $q^{\ell(u^{-1}v)}$ for $-1\le q\le 1$.
\end{abstract}

\section{Introduction}
Coxeter groups admit a natural combinatorial metric determined by their canonical generators. The relation between this metric and the geometry of the associated root system makes it possible to represent group elements by binary vectors, so that word distance becomes Hamming distance. This point of view also provides a direct connection with Hilbert space geometry and positive definite functions. The broader relationship between group length functions, positive-definite kernels and noncommutative operator inequalities was studied in Bo\.{z}ejko's 1989 paper~\cite{B1989}.

Bo\.{z}ejko, Januszkiewicz and Spatzier~\cite[Section~2, p.~64]{BJS} constructed a Hilbert space representation using the full set of roots of the Coxeter complex. In their notation the chamber distance $\rho$ satisfies $2\rho(x,y)=\|\alpha(x)-\alpha(y)\|^2$. The factor $2$ arises because each separating wall is counted twice, once for each of its two opposite roots. Although rescaling gives an exact squared Hilbert distance, it does not retain unit binary coordinates. Here we retain precisely one coordinate per opposite pair, choosing the positive root, to obtain an unscaled binary representation with
\[
 \ell(u^{-1}v)=d_H(b(u),b(v))=\|b(u)-b(v)\|_2^2.
\]
For finitely generated Coxeter groups, the same unscaled identity is stated explicitly in reflection coordinates by Fendler~\cite[Theorem~3]{Fendler}, who presents it as a reformulation of the result of Bo\.{z}ejko, Januszkiewicz and Spatzier. Under the natural bijection between positive roots and reflections, Fendler's reflection inversion sets correspond to the sets $\N(w)$ used below. Thus the exact metric identity is an established result, and the positive-root description provides its binary coordinate realization.

For finite Coxeter groups, isometric hypercube embeddability was also stated in Proposition~1 of Deza, Dutour Sikiri\'{c} and Shpectorov~\cite{DDS}. Root half-spaces also underlie the construction of CAT(0) cube complexes by Niblo and Reeves~\cite{NR}; the dimension of such a complex is distinct from the number of coordinates in the single Hamming cube considered here. The purpose of the present note is to give a unified algebraic proof in terms of inversion sets, valid for arbitrary Coxeter systems, and to identify the optimal dimension of the binary and squared Hilbert distance representations, with explicit examples for $I_2(4)$ and $S_4$. The classical negative type and positive definiteness consequences are included for completeness, together with their relation to further work on Coxeter length and positive definite functions.

\section{Preliminaries}
Let $(W,S)$ be a Coxeter system, with $S$ not necessarily finite. Thus $W$ has the presentation
\[
 W=\langle S\mid (st)^{m(s,t)}=e\text{ whenever }m(s,t)<\infty\rangle,
\]
where $m(s,s)=1$, and $m(s,t)=m(t,s)\in\{2,3,\ldots,\infty\}$ for $s\ne t$. For $w\in W$, let $\ell(w)$ be the minimal number of generators in an expression for $w$. We use the right Cayley graph $\Cay(W,S)$, with edges $\{w,ws\}$, $s\in S$. Its graph metric is
\begin{equation}\label{eq:wordmetric}
 \dist(u,v)=\ell(u^{-1}v).
\end{equation}

Let $R=R^+\sqcup R^-$ be the real root system of the standard geometric representation, with $R^-=-R^+$ and simple roots $\alpha_s$, $s\in S$. We use two standard root-system facts (see~\cite[Sections~5.4--5.7]{Humphreys}): each simple reflection $s$ maps $\alpha_s$ to $-\alpha_s$ and permutes $R^+\setminus\{\alpha_s\}$, and the length formula is
\begin{equation}\label{eq:length}
 \ell(w)=\#\{\alpha\in R^+:w\alpha\in R^-\}.
\end{equation}
The latter set is finite for every $w$, even when $R^+$ is infinite. These root facts follow from the usual finite-word length criterion and remain valid for arbitrary rank, as the action of any finite word and any individual root can be considered in a finite-rank standard parabolic subsystem. Define the inversion set associated with the right Cayley graph by
\begin{equation}\label{eq:inversion}
 \N(w)=R^+\cap wR^-=\{\alpha\in R^+:w^{-1}\alpha\in R^-\}.
\end{equation}
Since $\ell(w^{-1})=\ell(w)$, equation~\eqref{eq:length} implies $|\N(w)|=\ell(w)$.

\section{The embedding theorem}
For any index set $I$, write $\{0,1\}^{(I)}$ for the binary vectors with finite support. Two vectors are adjacent in this cube graph if they differ in exactly one coordinate. Its graph metric $d_H$ is the Hamming distance, equal to the number of differing coordinates. When $I$ is finite, this is the usual $|I|$-dimensional hypercube.

\begin{theorem}\label{thm:embedding}
For every Coxeter system $(W,S)$, put $d=|R^+|$, allowing $d$ to be an infinite cardinal. The mapping
\begin{equation}\label{eq:map}
 b:W\longrightarrow \cube\subset\ell^2(R^+;\R),
 \qquad b(w)=\mathbf{1}_{\N(w)},
\end{equation}
is an isometric embedding of the Cayley graph into the Hamming cube. More precisely, for all $u,v\in W$,
\begin{equation}\label{eq:main}
 \boxed{\ell(u^{-1}v)=d_H(b(u),b(v))
 =\|b(u)-b(v)\|_2^2.}
\end{equation}
\end{theorem}

\begin{proof}
The action of $W$ on $R$ commutes with negation. Therefore each set $wR^+$ contains exactly one root from every pair $\{\alpha,-\alpha\}$, $\alpha\in R^+$. The coordinate $b(w)_\alpha$ is $1$ precisely when the chosen root from this pair is $-\alpha$.

Denote symmetric difference by $\triangle$. Since $u$ is a bijection of $R$,
\begin{equation}\label{eq:sym}
 |uR^+\triangle vR^+|=|R^+\triangle u^{-1}vR^+|.
\end{equation}
For any $g\in W$, the roots in $R^+\setminus gR^+$ are exactly $\N(g)$, while the roots in $gR^+\setminus R^+$ are exactly $-\N(g)$. Consequently,
\begin{equation}\label{eq:factor}
 |R^+\triangle gR^+|=2|\N(g)|=2\ell(g).
\end{equation}
All these symmetric differences are finite, so the cardinalities in the calculation are ordinary nonnegative integers. On the other hand, each root pair contributes two roots to $uR^+\triangle vR^+$ exactly when the corresponding binary coordinates differ. Hence
\begin{align*}
 |\N(u)\triangle\N(v)|
 &=\tfrac12|uR^+\triangle vR^+|\\
 &=\tfrac12|R^+\triangle u^{-1}vR^+|\\
 &=\ell(u^{-1}v).
\end{align*}
Finally, because the coordinates of $b$ are binary,
\[
 \|b(u)-b(v)\|_2^2
 =\sum_{\alpha\in R^+}|b(u)_\alpha-b(v)_\alpha|^2
 =|\N(u)\triangle\N(v)|.
\]
Thus $b$ is an isometry for the Hamming metric, or equivalently an isometric embedding of $(W,\sqrt{d_S})$ for the ordinary Hilbert norm. The map is injective because $\ell(u^{-1}v)=0$ holds only for $u=v$. It takes values in the finite-support cube because $|\N(w)|=\ell(w)<\infty$.
\end{proof}

\paragraph{Normalization.} The corresponding centered all-root vector is
\[
 \widetilde b(w)=\mathbf{1}_{wR^+}-\mathbf{1}_{R^+}\in\ell^2(R;\R).
\]
For every $\alpha\in R^+$ its two coordinates at $\alpha$ and $-\alpha$ are $-b(w)_\alpha$ and $b(w)_\alpha$, respectively. Thus $\|\widetilde b(u)-\widetilde b(v)\|^2=2\ell(u^{-1}v)$, precisely the normalization appearing in~\cite[Section~2]{BJS}. Keeping only one coordinate per root pair removes the factor without rescaling the binary coordinates.

\section{Optimal dimension}
\begin{theorem}\label{thm:dimension}
Suppose that $W$ is finite, and let $w_0$ denote its longest element. Then the least dimension of a hypercube into which $\Cay(W,S)$ embeds isometrically is
\[
 D=|R^+|=\ell(w_0)=\operatorname{diam}\Cay(W,S).
\]
For an arbitrary Coxeter system, the least cube dimension and the least real Hilbert space dimension of a representation by squared distances are both $d=|R^+|$ (interpreted as a cardinal when infinite). If $S$ is at most countable and $W$ is infinite, then $d=\aleph_0$.
\end{theorem}
\begin{proof}
If $W$ is finite, choose $w_0$ with maximal word length. By the standard root-sign criterion for length, $\ell(w_0s)<\ell(w_0)$ implies $w_0\alpha_s\in R^-$ for every $s\in S$. As positive roots are nonnegative linear combinations of simple roots, $w_0R^+=R^-$. Equation~\eqref{eq:length} gives $\ell(w_0)=|R^+|$. The word metric is left invariant, so its diameter is the maximum word length. Theorem~\ref{thm:embedding} gives an embedding into a cube of dimension $D$; any smaller cube has diameter less than $D$ and cannot contain an isometric image. Also, $b(e)=0$ and $b(w_0)=\mathbf{1}_{R^+}$ are opposite vertices of the cube.

For the stronger Hilbert space statement, fix any positive root $\alpha$. There are $w\in W$ and $s\in S$ with $w\alpha_s=\alpha$ or $-\alpha$. The sets $wR^+$ and $wsR^+$ differ only in the pair $\{\alpha,-\alpha\}$, since $s$ changes the sign of only $\alpha_s$ among the positive roots. Thus
\begin{equation}\label{eq:edge}
 b(ws)-b(w)=\pm e_\alpha,
\end{equation}
where $e_\alpha$ is the corresponding coordinate unit vector. Because $b(e)=0$, the closed linear span of $b(W)$ is all of $\ell^2(R^+;\R)$.

Now let $f:W\to H$ be any map into a real Hilbert space satisfying $\|f(u)-f(v)\|^2=\ell(u^{-1}v)$. Replacing $f(w)$ by $f(w)-f(e)$, we may assume $f(e)=0$. Polarization then gives
\begin{equation}\label{eq:gram}
 \langle f(u),f(v)\rangle=\frac{\ell(u)+\ell(v)-\ell(u^{-1}v)}{2}
 =\langle b(u),b(v)\rangle.
\end{equation}
Equality of these Gram kernels makes $b(w)\mapsto f(w)$ extend to a well-defined linear isometry between their closed linear spans: every finite linear combination has the same norm on both sides. By~\eqref{eq:edge}, the span of $b(W)$ has Hilbert dimension $|R^+|$, which is therefore a lower bound for $H$. The construction~\eqref{eq:map} attains it. Every isometric cube embedding also gives a squared Hilbert distance representation after translating the image of $e$ to zero, proving the same lower bound for the cube dimension.

If $S$ is at most countable, then $W$ and $R^+$ are at most countable. If $R^+$ were finite, the embedding of Theorem~\ref{thm:embedding} would force $W$ to be finite as well. Hence $d=\aleph_0$ when $W$ is infinite and $S$ is at most countable. In any infinite Coxeter system the word length is unbounded: for infinite $S$, a product of $n$ distinct simple generators is reduced (each new simple root stays positive under the preceding generators); for finite $S$, each bounded-length ball is finite. Thus no longest element exists. If $S$ is infinite, then $|S|\le |R^+|\le |W|\,|S|=|S|$, so $d=|S|$. In particular, for uncountable $S$ the dimension is an uncountable cardinal, not merely the supremum of the finite word lengths.
\end{proof}

\begin{example}[The symmetries of a square: $I_2(4)$]\label{ex:dihedral}
For $m\ge 2$, the finite dihedral Coxeter group $I_2(m)=\langle s,t\mid s^2=t^2=(st)^m=e\rangle$ has $2m$ elements and $m$ positive roots. Its Cayley graph is the cycle $C_{2m}$, which embeds isometrically into the $m$-dimensional cube.

Consider explicitly the case $m=4$, the eight-element symmetry group of a square. We take
\[
 s(x,y)=(-x,y),\qquad t(x,y)=(y,x),
\]
so that $st$ is a rotation through $\pi/2$ and the longest element is
\[
 w_0=stst=tsts=-I,\qquad \ell(w_0)=4.
\]
The positive roots of the standard geometric representation, in the order used below, are
\begin{equation}\label{eq:dihedral-roots}
 \alpha_1=(1,0),\quad
 \alpha_2=\tfrac{1}{\sqrt2}(1,1),\quad
 \alpha_3=(0,1),\quad
 \alpha_4=\tfrac{1}{\sqrt2}(-1,1).
\end{equation}
Here $\alpha_s=\alpha_1$ and $\alpha_t=\alpha_4$ are the simple roots. With the convention~\eqref{eq:inversion}, the map $b(w)=\mathbf{1}_{\N(w)}$ has the following values. The rows follow the cyclic order in the right Cayley graph.

\begin{center}
\renewcommand{\arraystretch}{1.13}
\begin{tabular}{cclc}
\toprule
$w$ & $\ell(w)$ & $\N(w)$ & $b(w)$\\
\midrule
$e$ & $0$ & $\varnothing$ & \texttt{0000}\\
$s$ & $1$ & $\{\alpha_1\}$ & \texttt{1000}\\
$st$ & $2$ & $\{\alpha_1,\alpha_2\}$ & \texttt{1100}\\
$sts$ & $3$ & $\{\alpha_1,\alpha_2,\alpha_3\}$ & \texttt{1110}\\
$w_0=stst=tsts$ & $4$ & $\{\alpha_1,\alpha_2,\alpha_3,\alpha_4\}$ & \texttt{1111}\\
$tst$ & $3$ & $\{\alpha_2,\alpha_3,\alpha_4\}$ & \texttt{0111}\\
$ts$ & $2$ & $\{\alpha_3,\alpha_4\}$ & \texttt{0011}\\
$t$ & $1$ & $\{\alpha_4\}$ & \texttt{0001}\\
\bottomrule
\end{tabular}
\end{center}

Thus the embedded cycle is
\[
 0000\to1000\to1100\to1110\to1111
 \to0111\to0011\to0001\to0000.
\]
Successive edges change coordinates $1,2,3,4,1,2,3,4$. Every shortest arc has at most four edges and hence changes each coordinate at most once. Its length is therefore exactly the number of differing coordinates of its endpoints. This verifies directly, for every pair $u,v\in I_2(4)$, that
\begin{equation}\label{eq:dihedral-metric}
 \boxed{\dist(u,v)=d_H(b(u),b(v)).}
\end{equation}
Thus $b$ is an isometric embedding into the hypercube equipped with its Hamming metric, with no scaling factor. For instance,
\[
 \begin{aligned}
 \dist(s,t)&=d_H(\texttt{1000},\texttt{0001})=2,\\
 \dist(e,w_0)&=d_H(\texttt{0000},\texttt{1111})=4.
 \end{aligned}
\]
For binary vectors, Hamming distance also equals squared Euclidean distance, giving the equivalent identity $\|b(u)-b(v)\|_2^2=\dist(u,v)$.

\begin{figure}[htbp]
\centering
\includegraphics[width=0.90\linewidth]{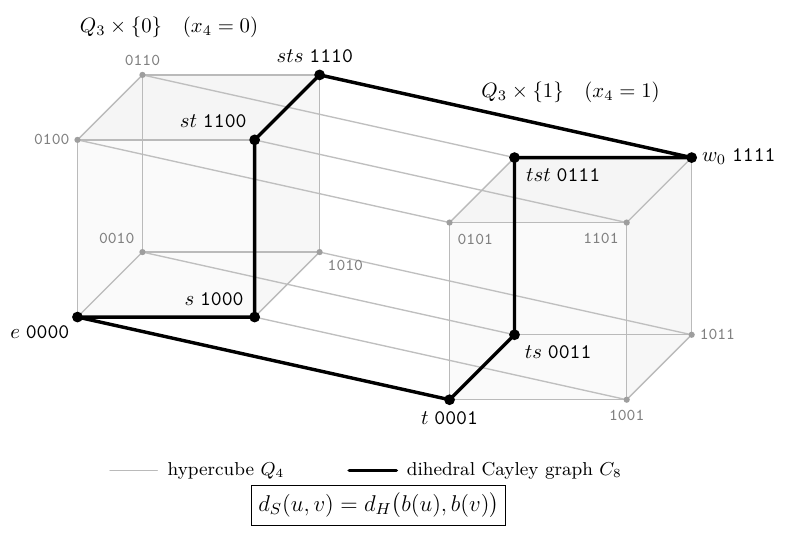}
\caption{The Cayley graph of $I_2(4)$ embedded isometrically in $Q_4$. The two perspective cubes have fourth coordinate $0$ and $1$; eight links join corresponding vertices. The dark vertices and thick edges form the cycle $C_8$, labelled by $w$ and $b(w)$. The gray structure completes the $16$ vertices and $32$ edges of $Q_4$. Hamming distance is the minimum number of cube edges on a connecting path and equals group distance exactly.}
\label{fig:dihedral-four}
\end{figure}

The dimension $4$ is minimal: the cycle has diameter $4$, whereas a $d$-dimensional cube has diameter $d$. Although eight elements admit three-bit identifiers, no three-bit encoding preserves all word distances. The Coxeter rank is $2$, while the isometric cube dimension is $4=|R^+|=\ell(w_0)$.

More generally, the angle between the two generating reflection axes for $I_2(m)$ is $\pi/m$; their product is a rotation through $2\pi/m$ up to orientation. The case $I_2(\infty)$ gives an infinite path and a countably infinite-dimensional cube.
\end{example}

\clearpage
\begin{example}[The symmetric group $S_4$ in the six-dimensional cube]\label{ex:s4}
Let $W=S_4$ with the Coxeter generators
\[
 s_1=(1\,2),\qquad s_2=(2\,3),\qquad s_3=(3\,4).
\]
We write $w=w(1)w(2)w(3)w(4)$ in one-line notation, so that right multiplication by $s_k$ exchanges the entries in positions $k$ and $k+1$. This is the Coxeter system of type $A_3$: its rank is $3$, while the six positive roots give six binary coordinates. In the standard unit-root normalization these roots are
\[
 R^+=\{(e_i-e_j)/\sqrt2:1\le i<j\le4\}.
\]
Order the coordinates by the value pairs
\begin{equation}\label{eq:s4-order}
 (12,13,14,23,24,34).
\end{equation}
For each value $i$, let $p_i(w)=w^{-1}(i)$ be its position in $w$. The inversion-set embedding of Theorem~\ref{thm:embedding} is then
\begin{equation}\label{eq:s4-map}
 b(w)=(b_{12},b_{13},b_{14},b_{23},b_{24},b_{34}),
 \qquad b_{ij}(w)=
 \begin{cases}
 1,&p_i(w)>p_j(w),\\
 0,&p_i(w)<p_j(w).
 \end{cases}
\end{equation}
Thus a coordinate records the relative order of two fixed values. The use of $w^{-1}$ agrees with the right-Cayley convention~\eqref{eq:inversion}. For example, $w=2413$ has position vector $(3,1,4,2)$, and therefore
\[
 b(2413)=\texttt{101001}.
\]
The complete list is given below; in each row $\ell(w)$ is also the number of $1$'s in $b(w)$.

\begin{center}
\small
\renewcommand{\arraystretch}{1.10}
\begin{tabular}{ccc@{\hspace{12mm}}ccc}
\toprule
$w$ & $\ell(w)$ & $b(w)$ & $w$ & $\ell(w)$ & $b(w)$\\
\midrule
\texttt{1234} & 0 & \texttt{000000} & \texttt{3124} & 2 & \texttt{010100}\\
\texttt{1243} & 1 & \texttt{000001} & \texttt{3142} & 3 & \texttt{010110}\\
\texttt{1324} & 1 & \texttt{000100} & \texttt{3214} & 3 & \texttt{110100}\\
\texttt{1342} & 2 & \texttt{000110} & \texttt{3241} & 4 & \texttt{111100}\\
\texttt{1423} & 2 & \texttt{000011} & \texttt{3412} & 4 & \texttt{011110}\\
\texttt{1432} & 3 & \texttt{000111} & \texttt{3421} & 5 & \texttt{111110}\\
\texttt{2134} & 1 & \texttt{100000} & \texttt{4123} & 3 & \texttt{001011}\\
\texttt{2143} & 2 & \texttt{100001} & \texttt{4132} & 4 & \texttt{001111}\\
\texttt{2314} & 2 & \texttt{110000} & \texttt{4213} & 4 & \texttt{101011}\\
\texttt{2341} & 3 & \texttt{111000} & \texttt{4231} & 5 & \texttt{111011}\\
\texttt{2413} & 3 & \texttt{101001} & \texttt{4312} & 5 & \texttt{011111}\\
\texttt{2431} & 4 & \texttt{111001} & \texttt{4321} & 6 & \texttt{111111}\\
\bottomrule
\end{tabular}
\end{center}

An adjacent-position swap changes the relative order of exactly the two values being exchanged. Hence it flips exactly one of the six bits. More generally, $d_H(b(u),b(v))$ counts the value pairs whose relative orders disagree in $u$ and $v$. Every adjacent swap corrects at most one such disagreement. Conversely, relabel the entries of $u$ by their positions in $v$ and apply adjacent inversion-removing swaps; each swap removes one disagreement and the process terminates at $v$. Thus the minimum number of swaps is exactly the number of disagreements, proving directly that
\begin{equation}\label{eq:s4-isometry}
 \boxed{\ell(u^{-1}v)=d_H(b(u),b(v))\qquad(u,v\in S_4).}
\end{equation}
As a concrete check away from the identity, take $u=2413$ and $v=3241$. Their images differ in three coordinates:
\[
 b(u)=\texttt{101001},\qquad b(v)=\texttt{111100},
 \qquad d_H(b(u),b(v))=3.
\]
Indeed, $u^{-1}v=4123$ has length $3$, and a shortest path is
\[
 2413\longrightarrow2431\longrightarrow2341\longrightarrow3241.
\]

The identity $1234$ and the longest element $w_0=4321$ map to opposite cube vertices:
\[
 b(1234)=\texttt{000000},\qquad b(4321)=\texttt{111111}.
\]
One geodesic between them, with the corresponding binary geodesic underneath, is
\[
\begin{gathered}
 1234\to2134\to2314\to2341\to3241\to3421\to4321,\\
 \texttt{000000}\to\texttt{100000}\to\texttt{110000}\to\texttt{111000}
 \to\texttt{111100}\to\texttt{111110}\to\texttt{111111}.
\end{gathered}
\]
The successive steps flip coordinates $12,13,14,23,24,34$. Consequently,
\[
 \operatorname{diam}\Cay(S_4,\{s_1,s_2,s_3\})=\ell(w_0)=6.
\]
Since a $d$-dimensional cube has diameter $d$, the dimension $6$ is minimal. The embedded graph has $24$ vertices and $36$ edges, and each vertex has degree $3$; the ambient cube $Q_6$ has $64$ vertices and $192$ edges.

\paragraph{Visualizing the embedding.}
Figure~\ref{fig:s4-ambient} displays the full cube as $Q_6=Q_3\mathbin{\square}Q_3$. The first three bits $(b_{12},b_{13},b_{14})$ give coordinates inside each small cube, and the last three bits $(b_{23},b_{24},b_{34})$ specify the cube. Six small cubes each contain four permutation images. The remaining two, indexed by $010$ and $101$, contain none: these codes impose cyclic, inconsistent relative orders on the values $2,3,4$.

\begin{figure}[p]
\centering
\includegraphics[width=\linewidth,height=0.78\textheight,keepaspectratio]{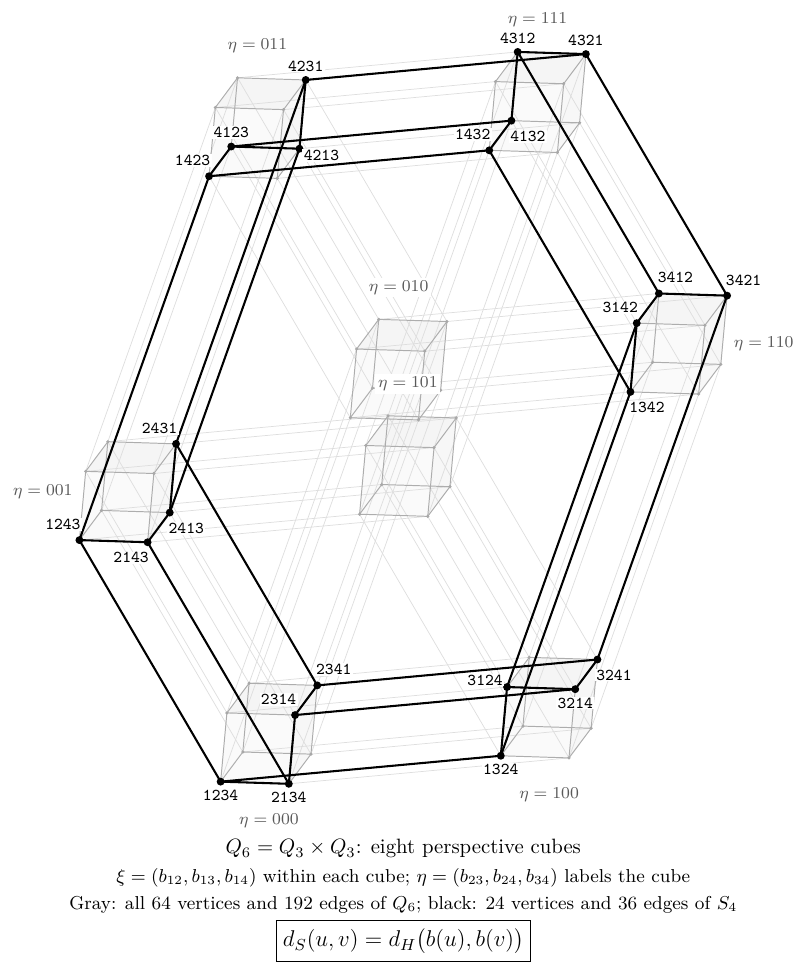}
\caption{The embedding $S_4\hookrightarrow Q_6$, with coordinates ordered as in~\eqref{eq:s4-order}. Eight small three-dimensional cubes and their corresponding-vertex links form the full six-dimensional cube. The dark vertices and edges are the $24$ permutation images and the $36$ edges of their Cayley graph; the light-gray structure shows the ambient cube. Crossings without dots are projection crossings. All graph distances between permutation images equal their Hamming distances.}
\label{fig:s4-ambient}
\end{figure}

A complementary spatial view is obtained from the affine map
\begin{equation}\label{eq:s4-projection}
 P(b)=(1,2,3,4)+\sum_{1\le i<j\le4}b_{ij}(e_i-e_j).
\end{equation}
For an embedded permutation this gives
\[
 P(b(w))=(p_1(w),p_2(w),p_3(w),p_4(w)).
\]
These $24$ position vectors lie in the three-dimensional affine hyperplane $\sum_i p_i=10$ and form the vertices of a permutohedron, whose graph is the skeleton of a truncated octahedron. Figure~\ref{fig:s4-permutohedron} shows this projection with the six-bit coordinates retained in the labels. The metric in~\eqref{eq:s4-isometry} is determined by these binary coordinates.

\begin{figure}[p]
\centering
\includegraphics[width=\linewidth,height=0.78\textheight,keepaspectratio]{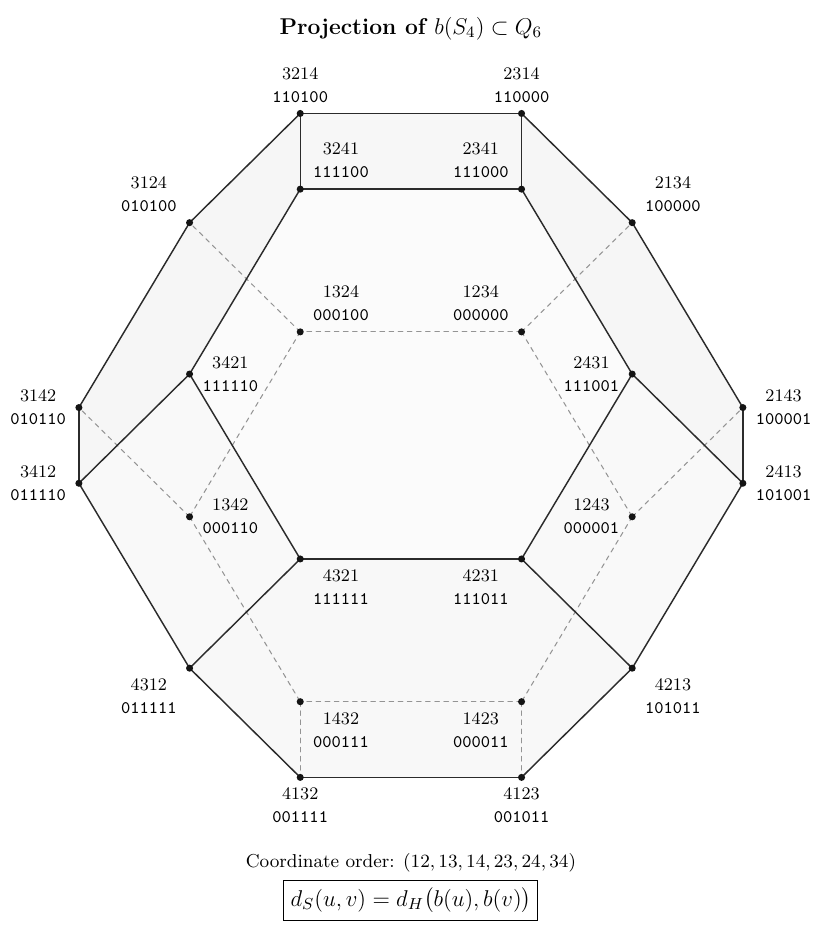}
\caption{A spatial projection of the embedded Cayley graph of $S_4$, obtained from~\eqref{eq:s4-projection}. The vertices are labelled by the one-line permutation and its six-bit image. Its $36$ edges correspond to adjacent-position swaps, each changing one bit. This permutohedron view displays the same graph as the dark subgraph of Figure~\ref{fig:s4-ambient}; the embedding distance remains exactly the Hamming distance in $Q_6$.}
\label{fig:s4-permutohedron}
\end{figure}
\end{example}

\clearpage

\section{Consequences for positive definite functions}
We record two classical consequences of the metric identity, following the negative type viewpoint of Bo\.{z}ejko, Januszkiewicz and Spatzier~\cite{BJS}. Their relationship with later work on operator-valued positivity, generalized lengths and weak amenability is discussed after the proofs.

\begin{corollary}\label{cor:negative}
The kernel $\ell(u^{-1}v)$ is conditionally of negative type: for all $w_1,\ldots,w_k\in W$ and real numbers $c_1,\ldots,c_k$ such that $\sum_i c_i=0$,
\[
 \sum_{i,j=1}^k c_i c_j\ell(w_i^{-1}w_j)
 =-2\Big\|\sum_{i=1}^k c_i b(w_i)\Big\|_2^2\le0.
\]
In particular, $w\mapsto\exp(-t\ell(w))$ is positive definite for every $t\ge0$.
\end{corollary}
\begin{proof}
Expand the squared distances in~\eqref{eq:main} using the inner product; the terms containing only $\|b(w_i)\|^2$ or $\|b(w_j)\|^2$ cancel because $\sum_i c_i=0$. The last assertion follows from Schoenberg's theorem~\cite{Schoenberg}.
\end{proof}

\begin{corollary}\label{cor:radial}
For every real $q\in[-1,1]$, the function $w\mapsto q^{\ell(w)}$ is positive definite, with $0^0=1$. The associated kernel is strictly positive definite on distinct group elements if $|q|<1$.
\end{corollary}
\begin{proof}
For any finite collection $w_1,\ldots,w_k$, let $F=\bigcup_{i=1}^k\N(w_i)$, a finite subset of $R^+$. Equation~\eqref{eq:main} shows that the kernel restricted to this collection is the restriction of the tensor product of $|F|$ copies of the matrix
\[
 M_q=\begin{pmatrix}1&q\\q&1\end{pmatrix}
\]
indexed by the two possible values of a binary coordinate. The eigenvalues of $M_q$ are $1+q$ and $1-q$, so the tensor product is positive semidefinite for $|q|\le1$ and positive definite for $|q|<1$. (For $F=\varnothing$ the tensor product is the scalar $1$.) Distinct group elements have distinct binary vectors, so restriction in this case gives a principal submatrix, which is positive definite for $|q|<1$. This proves both assertions.
\end{proof}

\paragraph{Completely positive maps and $q$-deformations.}
An early contribution to the operator-valued approach is Bo\.{z}ejko's construction of positive-definite kernels and its application to a noncommutative von Neumann inequality~\cite{B1989}. Bo\.{z}ejko and Speicher~\cite{BSpeicher} developed an operator-valued extension of positivity associated with Coxeter length: for amenable Coxeter groups, length-quasi-multiplicative maps determined by self-adjoint contractions satisfying the braid relations are completely positive. Their results connect Coxeter combinatorics with deformed commutation relations and operator spaces. In the symmetric-group setting, the geometry of the Cayley graph and the weights $q^{\ell(\pi)}$ in the $q$-Fock symmetrizers also enter Bo\.{z}ejko's ultracontractivity and strong Sobolev estimates for the $q$-Ornstein--Uhlenbeck semigroup, for $-1<q<1$~\cite{BUltracontractivity}.

\paragraph{Generalized lengths and type $B$.}
Bo\.{z}ejko and Szwarc~\cite{BSzwarc} studied positivity and invertibility of Poincar\'{e} series weighted by algebraic length, generalized Poincar\'{e} series, and associated representations of reflection groups. A two-parameter refinement occurs in the type $B$ $(\alpha,q)$-Fock space constructed by Bo\.{z}ejko, Ejsmont and Hasebe~\cite{BEH}. Bo\.{z}ejko and Ejsmont~\cite{BEjsmont} later introduced an alternative double Fock space construction. In both models, the symmetrizers use weights $\alpha^{\ell_1(w)}q^{\ell_2(w)}$, where $\ell_1$ counts occurrences of the sign-changing simple generator in a reduced word, $\ell_2$ counts the remaining generators, and $\ell=\ell_1+\ell_2$. These statistics also count sign changes of the two classes of positive roots~\cite[Remark~4.11]{BEjsmont}; setting $\alpha=q$ gives the weight $q^{\ell(w)}$. The dihedral example $I_2(4)$ above is the rank-two case $B_2$.

Further families of positive definite functions on Coxeter groups were studied by Bo\.{z}ejko, Gal and M{\l}otkowski~\cite{BGM}. Their Riesz--Coxeter products depend on the set of simple generators occurring in a reduced word. The associated colour-length counts distinct generators in that set, whereas $\ell$ counts all letters in a reduced word. They also study radial and colour-radial functions on dihedral groups and the infinite symmetric group, with applications to operator spaces and noncommutative probability.

M.~Bo\.{z}ejko and W.~Bo\.{z}ejko~\cite{BB2015} studied positive definite functions on permutation groups in connection with generalized Gaussian processes and random matrices. Their construction of a conditionally negative definite norm on the infinite symmetric group gives a further example of the link between combinatorial lengths and positive kernels.

\paragraph{Uniformly bounded representations and weak amenability.}
Bo\.{z}ejko and Picardello~\cite{BPicardello} used multiplier estimates on trees to establish weak amenability of amalgamated products of amenable groups over compact open subgroups. Mizuta~\cite{Mizuta} obtained corresponding estimates for finite-dimensional CAT(0) cube complexes and proved that groups acting properly on such complexes have Cowling--Haagerup constant $1$. For finitely generated Coxeter groups, Fendler~\cite{Fendler} proved weak amenability with the same constant. In the same finitely generated setting, Januszkiewicz~\cite{Januszkiewicz} showed that $w\mapsto z^{\ell(w)}$ is a coefficient of a uniformly bounded representation for every complex $z$ with $|z|<1$, using actions on products of trees, and also deduced weak amenability. These conclusions use additional representation and multiplier estimates beyond the elementary positive definiteness established above.

\section{Concluding remarks}
The inversion-set representation realizes the word metric of any Coxeter system simultaneously as a Hamming metric and as a squared Hilbert distance. The dimension is $d=|R^+|$ in all cases. For a finite group the length of the longest element gives exactly the number of required coordinates; for an infinite group one uses the finite-support cube on the positive roots instead. In particular, infinite dimension does not entail infinite support for any individual image vector. The direct calculation with root pairs also makes the normalization transparent: if both positive and negative roots are used as coordinates, a factor of $1/2$ is required in the squared distance. Restriction to one coordinate per root pair removes this factor. The binary representation thus gives a short, unified route from Coxeter group combinatorics to the classical negative type and positive definiteness results.

\end{document}